\documentclass[11pt,a4paper,twoside]{amsart}

\usepackage[utf8]{inputenc}
\usepackage[T1]{fontenc}
\usepackage{lmodern}

\usepackage{amsmath}
\usepackage{amssymb}
\usepackage{amsthm}
\usepackage{bbm}
\usepackage{mathrsfs}
\usepackage{mathtools}

\usepackage{graphicx}
\usepackage{float}
\usepackage{enumitem}
\usepackage[margin=1in]{geometry}

\usepackage[colorlinks=true,
            linkcolor=blue,
            citecolor=blue,
            urlcolor=blue]{hyperref}

\usepackage[capitalise,noabbrev]{cleveref}

\makeatletter

\renewcommand{\section}{%
    \@startsection{section}{1}{\z@}%
    {3ex plus 1ex minus .2ex}%
    {1.5ex plus .2ex}%
    {\normalfont\Large\bfseries\raggedright}%
}

\renewcommand{\subsection}{%
    \@startsection{subsection}{2}{\z@}%
    {2.5ex plus 1ex minus .2ex}%
    {1ex plus .2ex}%
    {\normalfont\large\bfseries\raggedright}%
}

\makeatother

\newcommand{\N}{\mathbb{N}}

\newcommand{\R}{\mathbb{R}}

\newcommand{\E}{\mathbb{E}}

\newcommand{\cp}{\mathcal{P}}

\newcommand{\cn}{\mathcal{N}}

\newcommand{\lra}{\Longrightarrow}

\newcommand{\fa}{\forall}

\newcommand{\es}{\varnothing}

\newcommand{\leqs}{\leqslant}
\newcommand{\geqs}{\geqslant}

\newcommand{\nin}{\notin}

\DeclareMathOperator{\conv}{conv}

\DeclareMathOperator{\sgn}{sgn}

\DeclareMathOperator{\inte}{int}

\theoremstyle{plain}

\newtheorem{thm}{Theorem}[section]
\newtheorem{lem}[thm]{Lemma}
\newtheorem{prop}[thm]{Proposition}
\newtheorem{cor}[thm]{Corollary}
\newtheorem{claim}[thm]{Claim}

\theoremstyle{definition}

\newtheorem{deft}[thm]{Definition}

\theoremstyle{remark}

\newtheorem*{claim*}{Claim}
\newtheorem*{rem*}{Remark}

\crefname{thm}{Theorem}{Theorems}
\crefname{lem}{Lemma}{Lemmas}
\crefname{prop}{Proposition}{Propositions}
\crefname{cor}{Corollary}{Corollaries}
\crefname{claim}{Claim}{Claims}
\crefname{conj}{Conjecture}{Conjectures}
\crefname{deft}{Definition}{Definitions}
\crefname{example}{Example}{Examples}
\crefname{rem}{Remark}{Remarks}

\title{The Erd\H{o}s--Szekeres Problem in Higher Dimensions}

\author{Yinghan Andie Shao}

\address{Department of Mathematics, EPFL, Switzerland}

\email{yinghan.shao@epfl.ch}

\begin{document}

\begin{abstract}
    Let $ES_d(n)$ be the smallest integer such that any set in $\R^d$ containing $ES_d(n)$ points in general position contains $n$ points in convex position. In this paper, we prove that 
    \[ES_d(n)\leqs 2^{O(n^{32/33}\log n)}\]
    for all $d \geqs 3$, improving the upper bound $ES_d(n)\leqs 2^{o(n)}$ established by Pohoata and Zakharov in 2022.

    AI was not used in any of the discovery of the mathematical proofs. 

    After the entire proof was discovered without the use of AI, the write up of the proof was polished using AI. More precisely, AI was used to correct grammar and spelling, rephrase sentences, and check for mistakes but it only found typos.

    AI was also used as a search engine to look for existing papers.
\end{abstract}

\maketitle


\section{Introduction}

A finite point set $X\subseteq\R^d$ is said to be in \emph{general position} if no $d+1$ points of $X$ lie on a common hyperplane. We say that a finite set of points $X$ is in
\emph{convex position} if
\[
x\nin\conv(X\setminus\{x\})
\]
for every $x\in X$.

Let $ES_d(n)$ denote the smallest integer $M$ such that every set of $M$ points in general position in $\R^d$ contains $n$ points in convex position.

In their famous paper from 1935, Erd\H{o}s and Szekeres~\cite{ES1} obtained the first quantitative bounds for $ES_2(n)$. Their paper contains two different proofs, both of which have proven to be very influential. The first proof is a cornerstone of  Ramsey theory. We recall that the Ramsey number $R_k(a,b)$ is the smallest number $n$ such that any red/blue coloring of the hyperedges of the complete $k$-uniform hypergraph on $n$ vertices contains a red clique of size $a$ or a blue clique of size $b$. Erd\H{o}s and Szekeres~\cite{ES1} obtained quantitative bounds for the number $R_k(a,b)$ and showed that $ES_2(n)\leqs R_4(5,n)$. Their second proof is geometric in nature, based on the notion of caps and cups and  gives a much better upper bound
\[
ES_2(n)\leqs \binom{2n-4}{n-2}+1.
\]
In 1935, Erd\H{o}s and Szekeres~\cite{ES1} conjectured that $ES_2(n)=2^{n-2}+1$. In 1960, they provided an explicit construction demonstrating that $ES_2(n)\geq 2^{n-2}+1$~\cite{ES2}. This conjecture remains open in spite of numerous serious attempts~\cite{KP,TV1,TV2}. In a remarkable breakthrough in 2016, Suk~\cite{suk} proved that $ES_2(n)=2^{n+o(n)}$, determining the asymptotic behavior of $\log ES_2(n)$. In 2017, Holmsen, Mojarrad, Pach and Tardos~\cite{pseudo}  improved the upper bound to $2^{n+O(\sqrt{n\log n})}$. Recently, Hu, Shao and Shen~\cite{hu} further improved the upper bound to $2^{n+O(n^{1/3})}$.

Erd\H{o}s and Szekeres~\cite{ES1} observed that their Ramsey argument easily extends to higher dimensions to give some quantitative bounds. However, a simple projection argument due to Valtr~\cite{valtr} shows that $ES_d(n)$ is non increasing in $d$. This raises the following natural question: What is the asymptotic behavior of $ES_d(n)$? In particular, for fixed $d\geq 3$, does $ES_d(n)$ have the same asymptotic behavior as $ES_2(n)$?

In a remarkable breakthrough in 2022, Pohoata and Zakharov~\cite{highdim} answered this question in the negative by showing that $ES_3(n)=2^{o(n)}$. More precisely, they proved that 
\[
ES_3(n)\leqs 2^{O(n/\log_{(5)}n)},
\]
where $\log_{(k)}$ denotes the $k$-th iterated logarithm.

On the other hand, K\'arolyi and Valtr~\cite{highconj} proved that $ES_3(n)\geq 2^{\Omega(\sqrt n)}$, and in 1989 F\"uredi conjectured that $ES_3(n)=2^{\Theta(\sqrt n)}$ (see~\cite{highconj}).

In this paper, we obtain the first polynomial saving in the
exponent of the upper bound for $ES_3(n)$.

\begin{thm}\label{thm}
    $$ES_3(n)\leqs2^{O(n^{32/33}\log n)}.$$
\end{thm}
By projection, the same upper bound holds for every $d\geq 3$.

\subsection{Overview}

Let $X\subset\R^3$ be a sufficiently large set in general position and suppose that it
contains no $n$ points in convex position. We first find $k$ pairwise disjoint tetrahedra
$S_1,\ldots,S_k$ with vertices in $X$ such that no plane meets four of them. For each $i=1,\ldots,k$, the subset $X_i=X\cap S_i$ contains at least $|X|/(nk^C)$ points, where $C$ is an absolute constant. From the point of view of convexity, the tetrahedra $S_i$ behave like individual points.

We plan to find $r$ tetrahedra in convex position, say $S_1,\ldots,S_r$ after relabelling,
and to choose sets $A_1\subseteq X_1$, $A_2\subseteq X_2$, $\ldots$, $A_r\subseteq X_r$,
each of size $a$, such that $A_1\cup\cdots\cup A_r$ is in convex position and $ar\ge n$.

\medskip\noindent
\textbf{Why only the neighbors matter.}
Viewing the tetrahedra $S_1,\ldots,S_r$ as points in convex position, let us first
consider the idealised case in which each $S_i$ has a bounded number of neighbors,
say at most $12$. For each $i$, let $P_i$ be the convex hull of the neighbors of $S_i$. We seek a \emph{$P_i$-cap} of size $a$, that is, a set $A_i\subseteq X_i$ of $a$ points disjoint from $P_i$ whose points are all vertices of $\operatorname{conv}(A_i\cup P_i)$.
It is easy to check that the sets $A_1,\ldots,A_r$ satisfy the desired properties.

\medskip\noindent
\textbf{Three lines through one point.}
We do not yet know the neighbors of $S_i$. Therefore, we consider every convex hull $P$ of at most $12$ other tetrahedra and call $P$ bad for $X_i$ if $X_i$ contains no $P$-cap of size $a$. The key observation is that \emph{before choosing the subfamily} we can mark three lines through a single point $x_i\in X_i$ so that every bad $P$ meets at least one of them.

For each bad $P$, a variant of the Erd\H{o}s--Szekeres cups and caps argument partitions $X_i$ into at most $n^{O(a)}$ classes so that the line through any two distinct points in the same class meets the interior of $P$. This partition may depend on $P$.

Fix a list of at most $81$ bad hulls. Put two points in the same group precisely when they
belong to the same class for every hull on the list. Thus the line through any
two distinct points in the same group meets every hull on the list. There are at most
$(n^{O(a)})^{81}=n^{O(a)}$ groups, so at most $n^{O(a)}$ points are alone in their group.

Since each hull is determined by at most $12$ tetrahedra, there are only $k^{O(1)}$
possible lists. Thus at most $k^{O(1)}n^{O(a)}$ points are alone in their group for
at least one list. Our choice of $|X|$ ensures that this number is less than $|X_i|$.

We can therefore fix $x_i\in X_i$ such that for every list there is a second point
$y$ in the same group as $x_i$. The line through $x_i$ and $y$ meets every hull on
that list. Crucially, $y$ may depend on the list, but $x_i$ remains fixed. A Helly-type
theorem now gives three lines through $x_i$ that together meet all the bad hulls.

\medskip\noindent
\textbf{Avoiding the lines.}
How do we find a family of tetrahedra $S_1,\ldots,S_r$ in convex position such that each $P_i$ is good for $X_i$ whenever $S_i$ has at most $12$ neighbors? This is the most technically difficult part of the proof.

We achieve both goals simultaneously by selecting from the $k$ tetrahedra a subfamily of size at least $c(\log k/\log\log k)^{1/32}$ (where $c>0$ is an absolute constant) such that the three marked lines of each selected $S_i$ miss the convex hull of the other
selected tetrahedra. Since each $S_i$ meets its own marked lines, it contains a point outside this hull. Thus the tetrahedra are in convex position. If $S_i$ has at most $12$ neighbors, $P_i$ misses all three lines and is therefore good for $X_i$.

\medskip\noindent
\textbf{Choosing the parameters.}
Take $a=\lceil n^{32/33}\rceil$, $r=\lceil n^{1/33}\rceil$ and $k=\lceil n^{D n^{32/33}}\rceil$, with $D$ large enough that $c(\log k/\log\log k)^{1/32}>2r$. By Euler's formula, at least $r$ of these tetrahedra have at most $12$ neighbors. Here the neighbors of each tetrahedron are always taken with respect to the entire selected family, thus do not change. Their caps give $ar\ge n$ points in convex position. Thus
\[
  \mathrm{ES}_3(n)\le k^{O(1)}n^{O(a)}
  = n^{O(n^{32/33})}
  = 2^{O(n^{32/33}\log n)}.
\]


\section{Preliminaries}

In this section, we collect several results and preliminary lemmas that we will need for the proof of $\cref{thm}$.

\noindent\textbf{Conventions and notation.}
    Throughout this paper, all logarithms are taken to base $2$. Unless stated otherwise, all finite geometric configurations, including their projections, are assumed to be in general position, with no collinearities, coplanarities or parallelisms except those forced by the hypotheses or the construction. Whenever necessary, we will apply sufficiently small perturbations to avoid such degeneracies without changing which subsets of the original point set are in convex position.

    We denote $[k]=\{1,\dots,k\}$. For a set $X$, we denote its convex hull and interior by $\conv(X)$ and $\inte(X)$, respectively. For two distinct points $p$ and $q$, $\ell_{p,q}$ denote the line passing through $p$ and $q$.

\begin{deft}[Family of sets in convex position]
    A family of sets $X_1,\dots,X_k\subseteq\R^d$ is said to be in \emph{convex position} if
    \[
    \conv(X_i)\cap
    \conv\left(\bigcup_{j\neq i}X_j\right)=\es
    \]
    for every $i\in[k]$. 
\end{deft}

Note that if $X_1,\dots,X_k$ are in convex position, then for any selection of $x_i\in X_i$ for each $i\in[k]$, the set $\{x_1,\dots,x_k\}$ is in convex position.

\begin{deft}[Caps relative to a convex set]
    Let $K\subseteq\R^d$ be a convex set. A finite set $A\subseteq\R^d$ disjoint from $K$ is called a $K$-cap if
    \[p\notin\conv\left(K\cup(A\setminus\{p\})\right)\]
    for every $p\in A$. Equivalently, $A$ is a $K$-cap if every point in $A$ is an extreme point of $\conv(A\cup K)$.
\end{deft}

\begin{deft}[Neighbors of simplices]\label{d1}
    Let $S_1,\dots,S_t\subseteq\R^3$ be simplices in convex position such that no plane intersects more than three of them.
    Choose $x_i\in S_i$ for each $i\in[t]$ and let
    \[
    K=\conv\{x_1,\dots,x_t\}.
    \]
    We say that $S_i$ and $S_j$ are neighbors if
    $x_ix_j$ is an edge of $K$.
    We write
    \[
    N_i=\{j\in[t]\setminus\{i\}\mid S_j\text{ is a neighbor of }S_i\}.
    \]
    Furthermore, let
    \[
    \cn_i=\conv\left(\bigcup_{j\neq i}S_j\right),
    \qquad
    \cn_i'=\conv\left(\bigcup_{j\in N_i}S_j\right).
    \]
\end{deft}

\begin{rem*}\phantomsection\label{r_def}
    The above definition of neighbors is independent of the choice of the representative points $x_i\in S_i$, $i\in[t]$. Indeed, since no plane intersects four distinct simplices, the orientation of any four points chosen from four distinct simplices remains unchanged as they vary within their respective simplices. Thus, the neighbors of each simplex remain unchanged.
\end{rem*}


\section{Main Intermediate Results}

In this section, we present the intermediate results needed to prove \cref{thm}. 

\subsection{Key Results}

We begin with a lemma that allows us to select a large family of large subsets of $X$ satisfying certain geometric properties.

\begin{lem}\label{selection1}
    Let $X \subseteq \R^3$ be a finite point set containing no $n$ points in convex position. For any $k \in \N$ with $|X|\geqs nk^C$, where $C$ is a sufficiently large absolute constant, there exist disjoint subsets $X_1,\dots,X_k$ of $X$, and simplices $S_1,\dots,S_k$ with vertices in $X$ such that
    \begin{itemize}
        \item[1.] {$|X_i|\geqs \frac{|X|}{nk^{O(1)}}$, $ \fa i =1,\dots,k$;}
        \item[2.] {$X_i \subseteq S_i$, $ \fa i =1,\dots,k$;}
        \item[3.] {all the $S_i$'s are disjoint;}
        \item[4.] {any plane in $\R^3$ intersects at most $3$ simplexes.}
    \end{itemize}
\end{lem}

The next corollary establishes a geometric property shared by the sets we wish to avoid.

\begin{cor}\label{coro_passline}
    Let $X_1,\dots,X_k$ and $S_1,\dots,S_k$ be as in \cref{selection1}, and let $E=138$ (this represents the maximum number of edges of $P_{I}$). Fix $i\in[k]$ and suppose that $X_i$ contains no $n$ points in convex position and that
    \[
    |X_i| > k^{81\cdot 12}\binom{n+a}{a}^{81E}.
    \]
    Define
    \[
    P_I=\conv\left(\bigcup_{j\in I}S_j\right),
    \]
    and let the family
    \[
    \cp_i=\left\{P_I \,\middle|\,
    \begin{array}{l}
        I\subseteq[k]\setminus\{i\},\quad 1\leqs |I|\leqs 12,\\
        X_i\text{ contains no }P_I\text{-cap of size }a
    \end{array}
    \right\}.
    \]
    Then there exist a point $x_i\in X_i$ and three lines $\ell_i^1,\ell_i^2,\ell_i^3$ passing through $x_i$ such that every $P_I\in\cp_i$ intersects at least one of these lines.
\end{cor}

The following lemma and corollary together allow us to select a large fraction of the simplices obtained in \cref{selection1} while avoiding the undesirable configurations described above.

\begin{lem}\label{selection2}
     Let $X_1,\dots,X_k$ and $S_1,\dots,S_k$ be the sets in \cref{selection1}. For each $i\in[k]$, let $x_i\in X_i$, and let $\ell_i^1,\ell_i^2,\ell_i^3$ be three lines passing through $x_i$, with direction vectors $v_i^1,v_i^2,v_i^3$, respectively. We can choose $k'=\Omega(\sqrt{k})$ simplices such that, after renumbering the simplices as $S_1,\dots,S_{k'}$ and all points and lines accordingly, we have the following property.  For any fixed $i$ all $1 \leqs h<i<j\leqs k'$ and $\alpha\in\{1,2,3\}$, the determinant
    \[
    \det(v_i^\alpha,p_h-x_i,p_j-x_i)
    \]
    has the same sign for all $p_j\in S_j$ and $p_h\in S_h$.
\end{lem}

\begin{cor}\label{coro_selection3}
     Let $X_1,\dots,X_{k'}$  and $S_1,\dots,S_{k'}$ be the sets selected in \cref{selection2}. We can choose
     \[
     k''=\Omega\left(\left(\frac{\log k'}{\log\log k'}\right)^{1/32}\right)
     \]
     simplices such that, after renumbering the simplices as $S_1,\dots,S_{k''}$ and all points and lines accordingly, we have for every $i\in[k'']$ and $\alpha\in\{1,2,3\}$,
     \[
     \ell_i^\alpha\cap\conv\left(\bigcup_{j\in[k'']\setminus\{i\}}S_j\right) =\es.
     \]
\end{cor}

\begin{rem*}\phantomsection\label{r_conv}
    The simplices $S_1,\dots,S_{k''}$ obtained in \cref{coro_selection3} are in convex position. Indeed, $x_1,\dots,x_{k''}$ are in convex position. Since no plane intersects four distinct simplices, the orientation of any four points chosen from four distinct simplices remains unchanged as they vary within their respective simplices. Thus, for any choice of $p_i\in S_i$, $i\in[k'']$, the points $p_1,\dots,p_{k''}$ are in convex position. Since each $S_i$ is convex, it follows that $S_1,\dots,S_{k''}$ are in convex position.
\end{rem*}

\subsection{Auxiliary Results}

We conclude this section with two elementary results that will be used in the proof of \cref{thm}. The following proposition allows us to consider only neighboring simplices when gluing relative caps together.

\begin{prop}\label{prop_glue}
    Let $S_1,\dots,S_t$ be as in \cref{d1}. For every $i\in[t]$ and every finite subset $A\subseteq S_i$, if $A$ is a $\cn_i'$-cap, then $A$ is also a $\cn_i$-cap.
\end{prop}

The following lemma bounds the number of neighbors for a large fraction of the simplices.

\begin{lem}\label{lem_count}
    In any convex polyhedron $G$, at least half of the vertices have degree at most $12$. 
\end{lem}


\section{Proof of the Main Theorem}

In this section, we will combine the results of the previous section to prove our main theorem.

\begin{proof}[Proof of \cref{thm}]

We are going to optimize for parameters $k,a$ at the end of the proof. (Roughly speaking, $k= 2^{\Theta(n^{32/33}\log n)}$ and $a\approx n\left(\frac{\log\log k}{\log k}\right)^{1/32}$.) Let $X\subseteq\R^3$ be a set of
    \[
    M=nk^{c_1+81\cdot 12}\binom{n+a}{a}^{81E}
    \]
    points, where $c_1$ is a sufficiently large absolute constant. Note $M=2^{\Theta(n^{32/33}\log n)}$. Suppose for a contradiction that $X$ contains no $n$ points in convex position.
    
    By \cref{selection1}, we obtain subsets $X_1,\dots,X_k$ of $X$ and simplices $S_1,\dots,S_k$ such that
    \[
    |X_i|>k^{81\cdot 12}\binom{n+a}{a}^{81E}
    \]
    for every $i\in[k]$. Let $x_i,l_i^1,l_i^2,l_i^3$ be as in \cref{coro_passline}. Applying \cref{selection2} and then \cref{coro_selection3}, we obtain, after renumbering, $k''$ simplices $S_1,\dots,S_{k''}$ such that for every $i\in[k'']$ and $\alpha\in\{1,2,3\}$,
    \[
    \ell_i^\alpha\cap\conv\left(\bigcup_{j\in[k'']\setminus\{i\}}S_j\right)=\es.
    \]
    By the \hyperref[r_conv]{remark} following \cref*{coro_selection3}, the simplices $S_1,\dots,S_{k''}$ are in convex position. By \cref{prop_glue}, for any finite set $A_i\subseteq S_i$, to ensure that $A_i$ is a $\cn_i$-cap, it suffices to show that $A_i$ is a $\cn_i'$-cap. By \cref{lem_count} and the \hyperref[r_def]{remark on neighbors}, there are at least $\lceil k''/2\rceil$ simplices satisfying $|N_i|\leqs 12$. After renumbering, we may assume that $|N_i|\leqs 12$ for every $i\in[\lceil k''/2\rceil]$.

    For each $i\in[\lceil k''/2\rceil]$, take $I=N_i$. We have
    \[
    \ell_i^\alpha\cap P_I=\es
    \]
    for every $\alpha\in\{1,2,3\}$. Thus, by \cref{coro_passline}, $P_I \nin \cp_i $, that is, $X_i$ contains a $P_I$-cap $A_i$ of size $a$. Since $P_I=\cn_i'$, it follows from \cref{prop_glue} that $A_i$ is a $\cn_i$-cap. Let 
    \[
    A=\bigcup_{i\in [\lceil k''/2\rceil]}A_i.
    \]
    Since $\cup_{j\in[\lceil k''/2\rceil]\setminus\{i\}}A_j\subseteq\cn_i$ for every $i\in[\lceil k''/2\rceil]$, the set $A$ is in convex position and $|A|=a\lceil k''/2\rceil$. Thus, it suffices to choose $a$ such that $a\lceil k''/2\rceil\geqs n$.
    
    It remains to choose the parameters. Since
    \[
    \lceil \frac{k''}{2} \rceil \geqs  c_2(\frac{\log k}{\log\log k})^{1/32}
    \]
    for some absolute constant $c_2>0$, we take
    \[
    a=\left\lceil\frac{n}{c_2}\left(\frac{\log\log k}{\log k}\right)^{1/32}\right\rceil.
    \]
    By the definition of $M$,
    \[
    \log M = O(\log n)+ O(\log k)+O(\log\binom{n+a}{a})\leqs O(\log k)+O(a\log\frac{e(n+a)}{a})\leqs O(\log k )+O(a\log n).
    \]
    Taking $\log k = \Theta(n^{32/33}\log n)$, we obtain $a=O(n(\frac{\log n}{n^{32/33}\log n})^{1/32})=O(n^{32/33})$. Hence,
    \[
    \log M=O(n^{32/33}\log n),
    \]
    completing the proof.
\end{proof}


\section{Proof of the Intermediate Results}


\subsection{Proof of \cref{selection1}}

\begin{proof}[Proof of \cref{selection1}]
    For $|X|$ sufficiently large, applying \cite[Theorem 1.2]{highdim} with a sufficiently large constant and taking any four of the resulting sets, we obtain subsets $Y_1,\dots,Y_4\subseteq X$ in convex position with $|Y_i|=\Omega(|X|)$. By \cite[Proposition 2.5]{highdim}, we obtain subsets $Z_i\subseteq Y_i$ with $|Z_i|=\Omega(|Y_i|)=\Omega(|X|)$ such that for any pairwise distinct $i_1,i_2,i_3,i_4\in[4]$,
    \[
    \conv(Z_{i_1}\cup Z_{i_2})\cap\conv(Z_{i_3}\cup Z_{i_4})=\es.
    \]
    In particular, $|Z_i|\geqs c|X|$ for some absolute constant $c>0$. Notice that any plane intersects at most three of the four convex hulls $\conv(Z_i)$. Indeed, otherwise, choosing one point from each convex hull on this plane, we obtain four points in convex position whose diagonals intersect, yielding a contradiction.
    
    Applying the same procedure to each of the four sets $Z_i'$, we obtain sixteen sets. After $r$ rounds, we obtain $s=4^r$ sets, denoted by $Z_1,\dots,Z_s$, with $|Z_i|\geqs c^r|X|$ for every $i\in[s]$, such that any plane intersects at most $3^r$ of their convex hulls.
    \begin{claim}\label{l1c}
        Let $K_1,\dots,K_t$ be compact convex sets in $\R^3$ such that any plane intersects at most $\lambda$ of them. Then there are at most $O(\lambda t^3)$ quadruples of these sets that can be intersected by a single plane.
    \end{claim}

    \begin{proof}[Proof of \cref{l1c}]
        We show by induction on $d$ (cf. \cite[Proposition 4.1]{count}) that if any hyperplane intersects at most $\lambda$ of the sets $K_i$, then at most $O_d(\lambda t^d)$ of the $(d+1)$-tuples can be intersected by a single hyperplane.
        
        For $d=1$, the assertion follows by counting the left endpoints of the intervals. 
    
        Suppose that the assertion holds for $d-1$. We call a $d$-tuple \emph{bad} if there exists a $(d-2)$-flat intersecting all its members. Project every $K_i$ orthogonally onto an arbitrary hyperplane $H$. The projection of any $(d-2)$-flat is contained in a hyperplane of $H$, and any such hyperplane intersects at most $\lambda$ of the projected sets. Thus, by the induction hypothesis, there are at most $O_d(\lambda t^{d-1})$ bad $d$-tuples. Hence, at most $O_d(\lambda t^d)$ of the $(d+1)$-tuples contain a bad $d$-tuple. Now, consider a $(d+1)$-tuple that can be intersected by a single hyperplane and contains no bad $d$-tuple. By \cite[Lemma 4.3]{count}, there exists a hyperplane tangent to $d$ of its members and intersecting the remaining one. By \cite[Lemma 4.2]{count}, any $d$-tuple that is not bad admits at most $2^d$ common tangent hyperplanes. Thus, there are at most
        \[
        2^d\binom{t}{d}\lambda=O_d(\lambda t^d)
        \]
        such $(d+1)$-tuples, as desired.   
    \end{proof}
    By \cref{l1c}, there are in total $O(3^rs^3)$ bad quadruples. Select each set $Z_i$ independently with probability $p$. Let $t$ denote the number of $Z_i$'s selected, and let $b$ denote the number of bad quadruples among them. Then
    \[
    \E[t]=sp \text{ and } \E[b] = O(3^rs^3p^4).
    \]
    Thus, there exists a selection such that
    \[
    t-b\geqs\E[t-b]\geqs sp-O(3^rs^3p^4).
    \]
    Taking
    \[
    p=\Theta\left(\left(\frac{1}{3^rs^2}\right)^{1/3}\right)
    \]
    with a sufficiently small implied constant and removing one set from each bad quadruple, we are left with at least
    \[
    \frac{sp}{2}=\Theta\left(\left(\frac{4}{3}\right)^{r/3}\right)
    \]
    sets containing no bad quadruple. Thus, taking $r=\Theta(\log k)$ sufficiently large, we obtain $k$ sets $Z_1,\dots,Z_k$, each of size at least $c^r|X|=|X|/k^{O(1)}$, such that any plane intersects at most three of their convex hulls.

    We now chose a simplex $S_i$ in each $\conv(Z_i)$. For each $Z_i$, let $\{z_1,\dots,z_{t_i}\}$ be the vertices of $\conv(Z_i)$. Since $X$ contains no $n$ points in convex position, $t_i < n$. Since $Z_i$ is in general position, all the faces of $\conv(Z_i)$ are triangles. Thus, by Euler's formula, $\conv(Z_i)$ has $2t_i-4\leqs 2n$ faces. Fix $z_1$ and let $F_1,\dots,F_{t_i'}$ be the faces not containing $z_1$. Since
    \[
    \bigcup_{j\in[t_i']}\conv(\{z_1\}\cup F_j)\supseteq Z_i,
    \]
    by the pigeonhole principle, one of these simplices, denoted by $S_i$, satisfies
    \[
    |Z_i\cap S_i|\geqs\frac{|Z_i|}{2n}\geqs\frac{|X|}{nk^{O(1)}}.
    \]
    Let $X_i=Z_i\cap S_i$. Since $S_i\subseteq\conv(Z_i)$ for every $i\in[k]$, all the desired properties are satisfied.
\end{proof}


\subsection{Proof of \cref{coro_passline}}

First, we introduce some definitions needed in the proof.

\begin{deft}[Cups and caps]
    Let $A=\{p_1,\dots,p_r\}\subseteq\R^2$ be a set of points with strictly increasing $x$-coordinates. We say that $A$ is a cup (respectively, cap) of size $r$ if the slopes of the segments $p_ip_{i+1}$, are strictly increasing (respectively, decreasing). 
\end{deft}

\begin{deft}[Angles]
    We call a convex set in $\R^2$ an angle if it is the intersection of two closed half-planes whose boundary lines are not parallel. We denote such an angle by $\angle BOC$, where $O$ is its vertex and $B,C$ are points distinct from $O$ lying on its two respective boundary rays.
\end{deft}

\begin{rem*}
    Let $K=\angle BOC$ be an angle such that every point vertically below $O$ belongs to $K$. If $A=\{p_1,\dots,p_r\}\subseteq\R^2\setminus K$ is a cap and the line through any two consecutive points of $A$ is disjoint from $K$, then $A$ is a $K$-cap.

    Indeed, since $K$ contains every point vertically below $O$, it contains a point below $\ell_{p_i,p_{i+1}}$ for every $i \in [r-1]$. But $K$ is a convex set, so all points of $K$ must also lie below $\ell_{p_i,p_{i+1}}$. Hence every point of $A$ is an extreme point of $\conv(A\cup K)$.
\end{rem*}

\begin{figure}[H]
    \centering
    \includegraphics[width=0.7\textwidth]{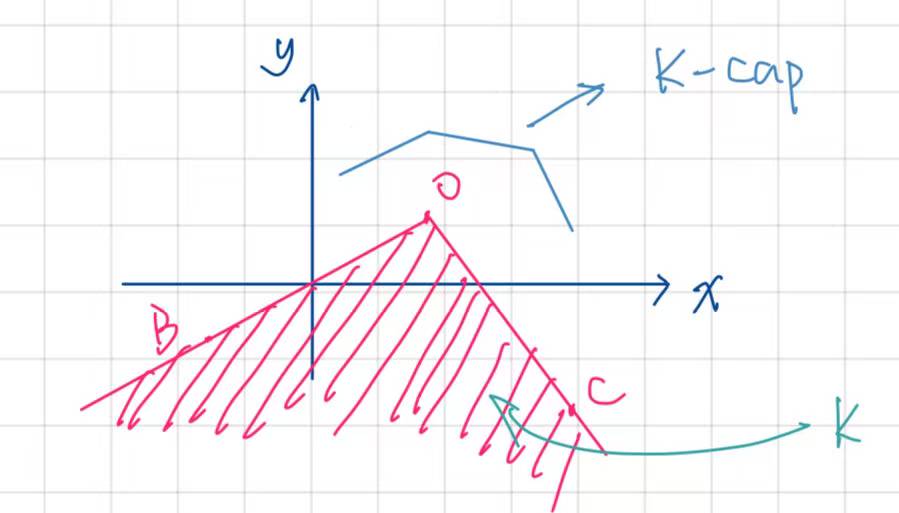}
    \caption{}
    \label{fig1}
\end{figure}

Next, we establish two results from which \cref{coro_passline} follows directly.

\begin{prop}\label{prop_passline}
    Let $P_1,\dots,P_t\subseteq\R^3$ be convex sets, and let $x\in\R^3\setminus\cup_{i=1}^t P_i$. Suppose that for any $J \subseteq[t]$ with $|J|\leqs 81$, there exists a line passing through $x$ that intersects $\inte(P_i)$ for every $i \in J$. Then there exist three lines passing through $x$ such that every $P_i$ intersects at least one of these lines. 
\end{prop}

\begin{cor}\label{coro_badline}
    Let $X_1,\dots,X_k$ and $S_1,\dots,S_k$ be as in \cref{selection1}, and let $E=138$. Fix $i\in[k]$ and suppose that $X_i$ contains no $n$ points in convex position and that
    \[
    |X_i| > k^{12\cdot 81}\binom{n+a}{a}^{81E}.
    \]
    Let
    \[
    \cp_i=\left\{P_I \,\middle|\,
    \begin{array}{l}
        I\subseteq[k]\setminus\{i\},\quad 1\leqs |I|\leqs 12,\\
        X_i\text{ contains no }P_I\text{-cap of size }a
    \end{array}
    \right\}.
    \]
    Then there exists $x_i\in X_i$ such that for every
    $\cp'\subseteq\cp_i$ with $|\cp'|\leqs 81$,
    there exists $p\in X_i\setminus\{x_i\}$ such that
    \[
    \ell_{x_i,p}\cap\inte(P_I)\neq\es
    \qquad\text{for every }P_I\in\cp'.
    \]
\end{cor}

We are now ready to prove \cref{coro_passline}.

\begin{proof}[Proof of \cref{coro_passline}]
    Fix $i\in[k]$ and let
    \[
    \cp_i'=\{P_I\in\cp_i\mid x_i\notin P_I\}.
    \]
    By \cref{coro_badline}, for any $81$ or fewer sets in $\cp_i'$, there exists a line through $x_i$
    intersecting the interior of each of them. Applying \cref{prop_passline}, we obtain three lines
    $\ell_i^1,\ell_i^2,\ell_i^3$ through $x_i$ such that every member of $\cp_i'$ intersects
    at least one of these lines. Since every set in $\cp_i\setminus\cp_i'$ contains $x_i$, it intersects all three lines, as desired.
\end{proof}


\subsection{Proof of \cref{prop_passline}}

We first establish the following planar lemma, from which \cref{prop_passline} follows directly.

\begin{lem}\label{lp1}
    Let $Q_1,\dots, Q_t \subseteq \R^2$ be sets, each of which is the union of at most two disjoint convex open sets. Suppose that any $81$ or fewer of these sets share a common point. Then we can choose a nonempty convex open subset $Q_i'\subseteq Q_i$ for every $i \in [t]$ and find three regions $H_1,H_2,H_3$ in $\R^2$ such that
    \begin{enumerate}[label=(\roman*)]
            \item\label{cond1} For every $i\in [t]$, there exists $\alpha \in \{1,2,3\}$ such that $Q_i' \subseteq H^\alpha$.
            \item\label{cond2} For every $\alpha\in\{1,2,3\}$, any three or fewer of the sets $Q_i'$ contained in $H^\alpha$ share a common point.
    \end{enumerate}
\end{lem}

\begin{proof}[Proof of \cref{prop_passline}]
    Let $H$ be a plane not containing $x$, and for each $i \in [t]$, define
    \[
    Q_i=\{y\in H\mid \ell_{x,y}\cap\inte(P_i)\neq\es\}.
    \]
    Since $P_i$ is convex, $Q_i$ is the union of at most two disjoint open convex sets, denoted by $Q_i^+$ and $Q_i^-$ respectively. Since by assumption, any $81$ or fewer of the sets $P_i$'s share a common point, any $81$ or fewer of the sets $Q_i$'s also intersect a common line, satisfying the conditions of \cref{lp1}. Let $Q_1',\dots,Q_t'$, and $H_1,H_2,H_3$ be those found in \cref{lp1}. By \ref{cond2} and Helly's theorem, for each $\alpha\in\{1,2,3\}$, there exists a point $x^\alpha\in H_\alpha$ belonging to every $Q_i'$ contained in $H^\alpha$. Let 
    \[
    \ell^\alpha=\ell_{x,x^\alpha}.
    \]
    By the definition of $Q_i$, $\ell^\alpha$ intersects $P_i$ if $Q_i'\subseteq H^\alpha$. It follows from \ref{cond1} that every $P_i$ intersects at least one of the three lines $\ell^1,\ell^2,\ell^3$, as desired.
\end{proof}

It remains to prove \cref{lp1}. Before that, establish two auxiliary claims. Note that neither claim requires the sets $Q_i$ to be convex.

     \begin{claim}\label{clp1}
         Let $Q_1,\dots,Q_t \subseteq\R^2$ be open sets such that any $3s$ or fewer of them share a common point. Then there exists a point $c \in \R^2$ such that, for every line $\ell$ through $c$, both open half-planes determined by $\ell$ contain a common point of any $s$ or fewer of the sets $Q_i$.
     \end{claim}

     \begin{proof}[Proof of \cref{clp1}]
        For any $J\subseteq[t]$ with $|J|\leqs s$, let $R_J=\bigcap_{i\in J}Q_i$. By assumption, any three or fewer of the sets $R_J$ share a common point, and so do their convex hulls. By Helly's theorem, there exists $c\in\R^2$ belonging to every $\conv(R_J)$.

        Fix any line $\ell$ through $c$ and any $J\subseteq[t]$ with $|J|\leqs s$. Since $R_J$is open, so is $\conv(R_J)$. Thus, both open half-planes determined by $\ell$ intersect $\conv(R_J)$. If either closed half-plane contained $R_J$, it would also contain $\conv(R_J)$. Hence both open half-planes determined by $\ell$ intersect $R_J$, as desired.
    \end{proof}

     \begin{claim}\label{clp2}
         Let $Q_1,\dots,Q_t \subseteq\R^2$ be open sets such that any $2s$ or fewer of them share a common point. Then for every line $\ell\subseteq\R^2$, at least one of the two open half-planes determined by $\ell$ contains a common point of any $s$ or fewer of the sets $Q_i$.
     \end{claim}

     \begin{proof}[Proof of \cref{clp2}]
         Fix any line $\ell$, and let the two open half-planes be $H^+$ and $H^-$. Suppose for a contradiction that neither $H^+$ nor $H^-$ satisfies the desired condition. Then there exist $J,J'\subseteq[t]$ with $|J|,|J'|\leqs s$ such that 
         \[
         H^+\cap(\bigcap_{i \in J}Q_i)=\es \text{ and } H^-\cap(\bigcap_{i \in J'}Q_i)=\es.
         \]
         Since $|J\cup J'|\leqs 2s$, we have by assumption that
         \[
         \es \neq\bigcap_{i \in J\cup J'}Q_i \subseteq\ell.
         \]
         Since each $Q_i$ is open, so is $\cap_{i \in J\cup J'}Q_i$, but a nonempty open set cannot be contained in a line, yielding a contradiction.
     \end{proof}

We are now ready to prove the lemma.

     \begin{proof}[Proof of \cref{lp1}]
    For each $i\in[t]$, write $Q_i=Q_i^1\cup Q_i^2$, where $Q_i^1$ and $Q_i^2$ are disjoint open convex sets and $Q_i^1\neq\es$. Let $\ell_i$ be a line separating them whenever $Q_i^2\neq\es$. When applying \cref{clp1,clp2} within an open set
    $U$, we always implicitly replace each $Q_i$ by $Q_i\cap U$. For each line $L_j$ defined below, denote the two open half-planes determined by $L_j$ by
    $L^{j+}$ and $L^{j-}$. 
    
    By \cref{clp1} with $s=27$, there exists a line $L_1$ such that both $L^{1+}$ and $L^{1-}$ contain a common point of any $27$ or fewer of the sets $Q_i$. Applying \cref{clp1} within $L^{1+}$ and $L^{1-}$ with $s=9$, we find two points $c_{1+}$ and $c_{1-}$, respectively. 
    
    Let $L_2=\ell_{c_{1+},c_{1-}}$ and let 
    \[
    H'^1=L^{1+}\cap L^{2+},\ H'^2=L^{1-}\cap L^{2-},
    \]
    \[
    H'^3=L^{1+}\cap L^{2-}.
    \]
    Then any $9$ or fewer sets $Q_i$ share a common point in each $H'^\alpha$. Apply \cref{clp1} within $H'^1$ and $H'^2$ with $s=3$, we find two points $c_1$ and $c_2$, respectively. Let $L_3=\ell_{c_1,c_2}$. Apply \cref{clp2} within $H'^3$ with $s=3$ and $\ell=L_3$, we find that at least one of $H'^3\cap L^{3+}$ and $H'^3\cap L^{3-}$ contains a common point of any $3$ or fewer of the sets $Q_i$. Without loss of generality, assume that it is $H'^3\cap L^{3+}$. Let 
    \[
    H^1= H'^1\cap L^{3-},\  H^2= H'^2\cap L^{3-},\  H^3=H'^3\cap L^{3+}.
    \]
    
    By construction, each $H^\alpha$ is convex and contains a common point of any $3$ or fewer of the sets $Q_i$. Fix $i\in[t]$. If $Q_i^1=Q_i$, let $Q_i'=Q_i\cap H^1$. Otherwise, since $H^1,H^2,H^3$ are in convex position, there is at least one of them, denoted by $H^\alpha$, that is disjoint from $\ell_i$. Let $Q_i'=Q_i\cap H^\alpha$. Since $H^\alpha$ intersects exactly one of $Q_i^1$ and $Q_i^2$, $Q_i'$ is convex. It follows that conditions \ref{cond1} and \ref{cond2} are satisfied, as desired.
\end{proof}

\begin{figure}[H]
    \centering
    \includegraphics[width=0.7\textwidth]{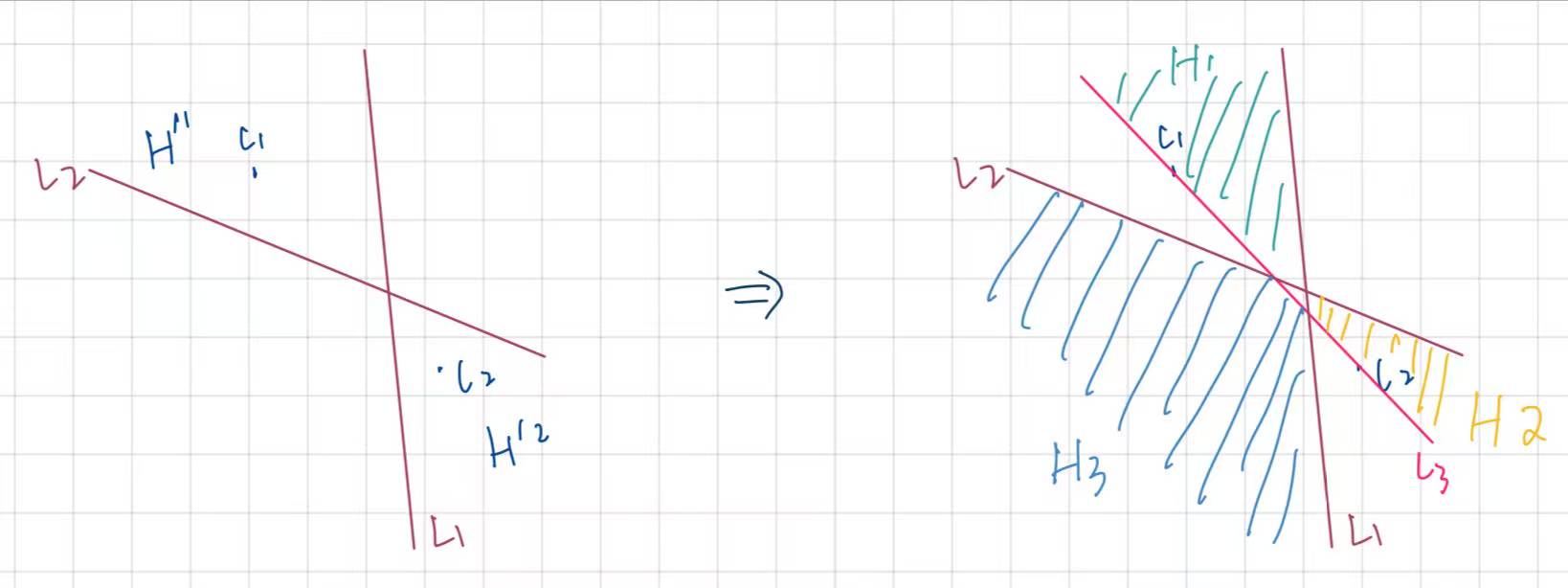}
    \caption{}
    \label{fig3}
\end{figure}


\subsection{Proof of \cref{coro_badline}}

To prove this corollary, we need the following lemma.

\begin{lem}\label{findF}
    Let $X_1,\dots,X_k$ and $S_1,\dots,S_k$ be as in \cref{selection1}. Fix any $i \in [k]$ and take $I\subseteq[k]\setminus\{i\}$ with $1\leqs |I|\leqs 12$. If $X_i$ contains neither a $P_I$-cap of size $a$ nor $n$ points in convex position, then there exists a function $F_I$ with at most $\binom{n+a}{a}^{E_I}$ distinct values such that for any distinct points $p,q\in X_i$,
    \[
    F_I(p)=F_I(q) \lra \ell_{p,q}\cap\inte(P_I)\neq\es,
    \]
    where $E_I=E(P_I)$ is the number of edges in $P_I$.
\end{lem}

Before proving \cref{findF}, we first consider a special two-dimensional case.

\begin{claim}\label{cl1}
    Let $Y\subseteq\R^2$ be a finite point set, and let $K= \angle BOC$ be an angle. If $Y$ contains neither a $K$-cap of size $a$ nor $n$ points in convex position, then there exists a function $f$ with at most $\binom{n+a}{a}$ distinct values such that for any distinct points $p,q\in Y$,
    \[
    f(p)=f(q) \lra \ell_{p,q}\cap K\neq\es.
    \]
\end{claim}
\begin{proof}[Proof of claim]
    Choose a coordinate system such that every point vertically below $O$ belongs to $K$ and all points in $Y$ have distinct $x$-coordinates. Since any line through a point $p \in K$ must intersect $K$, we may assume that $A\cap K=\es$.  For each $p\in Y$ and $t\in\R$, let $x_p(t)$ (respectively, $y_p(t)$) be the maximum size of a subset $A\subseteq Y$ satisfying the following conditions:
    \begin{enumerate}[label=(\roman*)]
           \item $A$ is a cup (respectively, a cap).
        \item $p$ is the rightmost point of $A$.
        \item \label{cond}The line through any two consecutive points of $A$ is disjoint from $K$.
        \item If $|A|\geqs 2$, the slope of the last edge of $A$ is at most (respectively, at least) $t$ .
    \end{enumerate}
        Fix $p \in Y$. Since every cap satisfying \ref{cond} is also a $K$-cap, we have by assumption that $x_p(t)\leqs n$ and $y_p(t) \leqs a$.  As $t$ increases, $x_p(t)$ is nondecreasing and $y_p(t)$ is nonincreasing. List the distinct values of $(x_p(t),y_p(t))$ in order of increasing $t$, placing $(0,a)$ first and $(n,0)$ last. Between consecutive pairs, take all required unit steps to the right and then all required steps down, forming a path. Encode a step to the right by $1$ and a step down by $0$. Define $f(p)$ to be the resulting sequence. Thus, $f$ takes at most $\binom{a+n}{a}$ distinct values.
        
        Let $p,q$ be distinct points in $Y$ with $p$ on the left, and suppose that $f(p)=f(q)$. Suppose for a contradiction that $\ell_{p,q}\cap K=\es$, and let $t$ be the slope of $\ell_{p,q}$. Then appending $q$ to a cup (respectively, cap) attaining $x_p(t)$ (respectively, $y_p(t)$) yields a cup (respectively, cap) ending at $q$ satisfying the same conditions. Hence
        \[
            x_q(t)\geqs x_p(t)+1\text{ and }y_q(t)\geqs y_p(t)+1.
        \]
        Since $f(p)=f(q)$, both $(x_p(t),y_p(t))$ and $(x_q(t),y_q(t))$ lie on the same path. However, a path whose horizontal coordinate never decreases and whose vertical coordinate never increases cannot visit both pairs, thus $f(p)\neq f(q)$, yielding a contradiction.
\end{proof}

We can now prove \cref{findF} using \cref{cl1}.

\begin{proof}[Proof of \cref{findF}]
    Fix an edge $e$ of $P_I$, and let $\pi_e$ denote the orthogonal projection onto a plane perpendicular to $e$. Let $Y=\pi_e(X_i)$, $Q=\pi_e(P_I)$ and $O=\pi_e(e)$. Let $B$ and $C$ be the two vertices of $Q$ adjacent to $O$, and let $K_e=\angle BOC$. By \cref{cl1}, there exists a function $f_e$ with at most $\binom{n+a}{a}$ distinct values such that for any distinct points $p,q\in Y$,
    \[
    f_e(p)=f_e(q) \lra \ell_{p,q}\cap K_e\neq\es.
    \]
    Let $e_1,\dots,e_E$ be the edges of $P_I$. For each $p\in X_i$, define
    \[
    F_I(p)=f_{e_1}(\pi_{e_1}(p))\cdots f_{e_E}(\pi_{e_E}(p))
    \]
    to be the concatenation of the corresponding binary sequences. Thus, $F_I$ takes at most $\binom{n+a}{a}^E$ distinct values. 
    
    Let $p,q\in X_i$ be distinct and let $\ell=\ell_{p,q}$. We will show that if $\ell \cap P_I=\es$, then $F_I(p)\neq F_I(q)$. Suppose that $\ell \cap P_I=\es$. Then there exists a supporting plane $H$ of $P_I$ containing an edge $e \subseteq P_I$ and separating $\ell$ and $P_I$, with $\ell\cap H=\es$. Let $\ell'=\pi_e(\ell)$ and $h=\pi_e(H)$. Since $h$ separates $K_e$ from $\ell'$, we have $\ell' \cap K_e=\es$.   
    \begin{figure}[H]
    \centering
    \includegraphics[width=0.7\textwidth]{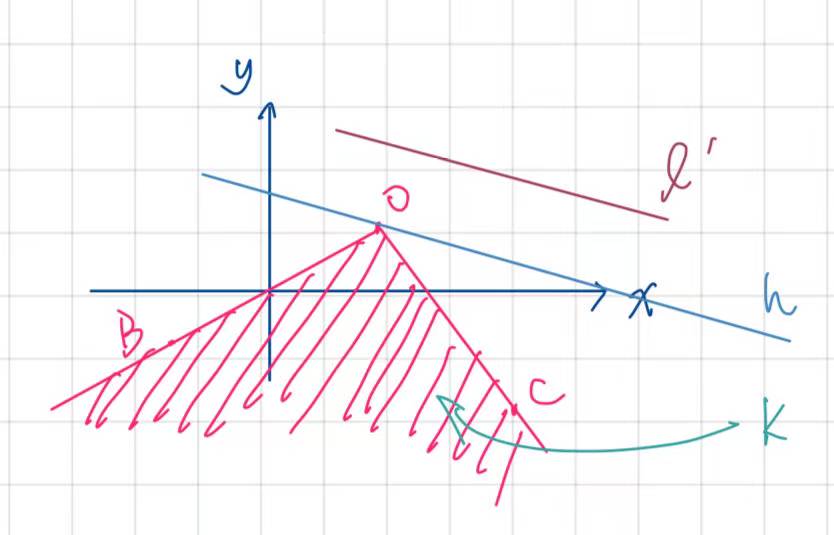}
    \caption{}
    \label{fig2}
    \end{figure}
    By \cref{cl1}, we have $f_e(\pi_e(p))\neq f_e(\pi_e(q))$, which implies that $F_I(p)\neq F_I(q)$, yielding a contradiction.
\end{proof}

Finally, we can prove \cref{coro_badline} using \cref{findF}.

\begin{proof}[Proof of \cref{coro_badline}]
    We prove the assertion for any $E$ satisfying $E_I\leqs E$ for every $P_I\in\cp_i$.
    For each $P_I\in\cp_i$, let $F_I$ be the function given by \cref{findF}. For each subset $\cp' \subseteq \cp_i$ with $|\cp'|\leqs 81$, define the function $F_{\cp'}$ by
    \[
    F_{\cp'}(p)=(F_I(p))_{P_I\in\cp'}.
    \]
    Since $F_{\cp'}$ takes at most $\binom{n+a}{a}^{81E}$ distinct values, there are at most $\binom{n+a}{a}^{81E}$ points in $X_i$ whose image under $F_{\cp'}$ is unique. Remove these points for every choice of $\cp'$. Since there are at most $(|\cp_i|+1)^{81}\leqs k^{12\cdot 81}$ choices of $\cp'$, we remove at most
    \[
    k^{12\cdot 81}\binom{n+a}{a}^{81E}<|X_i|
    \]
    points in total. Take $x_i$ to be any point remaining. For every $\cp'\subseteq\cp_i$ with $|\cp'|\leqs 81$, there exists $p\in X_i\setminus\{x_i\}$ such that $F_{\cp'}(x_i)=F_{\cp'}(p)$. By \cref{findF}, $\ell_{x_i,p}\cap\inte(P_I)\neq\es $ for every $P_I\in\cp'$.

    Since each $P_I$ has at most $4\cdot 12=48$ vertices, Euler's formula gives $E_I\leqs 3\cdot 48-6=138$. Thus, we may take $E=138$, as desired.
\end{proof}


\subsection{Proof of \cref{selection2}}

\begin{proof}[Proof of \cref{selection2}]
    By assumption, any plane intersects at most three distinct simplices $S_i$. Fix $\alpha\in\{1,2,3\}$. We say a triplet $(i,h,j)$ of pairwise distinct indices is \emph{foul} if
    \[
    \det(v_i^\alpha,p_h-x_i,p_j-x_i)=0
    \]
    for some $p_h\in S_h$ and $p_j\in S_j$. We say an unordered pair $\{h,j\}$ is \emph{$i$-foul} if $(i,h,j)$ is foul.

    Fix $i\in[k]$ and let $\ell=\ell_i^\alpha$. Suppose that there exists $i' \neq i$ such that $\ell \cap S_{i'}\neq \es$. Then any plane containing $\ell$ intersects at most one simplex other than $S_i$ and $S_{i'}$. Thus, every $i$-foul pair must contain $i'$, and hence there are at most $k-2$ such pairs.

    Otherwise, project the simplices orthogonally onto a plane perpendicular to $\ell$. Let $O$ be the image of $\ell$, and let $D$ be a circle centered at $O$. By abuse of notation, we still denote the image of each simplex $S_j$ by $S_j$. For each $j \neq i$, let
    \[
    a_j=\{p\in D\mid \ell_{O,p}\cap S_j\neq\es\}.
    \]
    Since $S_j$ is convex and does not contain $O$, $a_j$ is the union of two disjoint antipodal arcs. Moreover, $\{h,j\}$ is $i$-foul if and only if $a_h\cap a_j\neq\es$. Since any plane containing $\ell$ intersects at most two simplices other than $S_i$, every point of $D$ belongs to at most two arcs. Orienting $D$ clockwise, we see that two arcs intersect only if one contains the starting point of the other. Thus there are at most $2(k-1)$ pairs of intersecting arcs. Hence, by antipodal symmetry, there are at most $k-1$ $i$-foul pairs.

    Summing over $i \in [k]$ and $\alpha\in\{1,2,3\}$, we obtain in total at most $3k^2$ foul triplets, counting only those with $h<j$. Select each simplex $S_i$ independently with probability $p$. Let $t$ denote the number of $S_i$'s selected, and let $b$ denote the number of foul triplets among them. Then
    \[
    \E[t]=kp \text{ and } \E[b]\leqs 3k^2p^3.
    \]
    Thus, there exists a selection such that
    \[
    t-b\geqs\E[t-b]\geqs kp-3k^2p^3.
    \]
    Taking
    \[
    p = \frac{1}{3\sqrt{k}}
    \]
    and removing one simplex from each foul triplet, we are left with at least 
    \[
    k'=\lceil kp-3k^2p^3\rceil= \lceil\frac{2}{9}\sqrt{k}\rceil=\Omega(\sqrt{k})
    \]
    simplices containing no foul triplet. Thus, by continuity, the determinant has the same sign for all $p_h\in S_h$ and $p_j\in S_j$, as desired.
\end{proof}

\subsection{Proof of \cref{coro_selection3}}

We first prove a simpler version of \cref{coro_selection3} in which the simplices are replaced by points.

\begin{prop}\label{selectpt}
    Let $x_1,\dots,x_{k'}$ be points in $\R^3$. For each $i\in[k']$, let $\ell_i^1,\ell_i^2,
    \ell_i^3$ be three lines passing through $x_i$ but containing no other $x_j$. We can select 
    \[
    k''=\Omega\left(\left(\frac{\log k'}{\log \log k'}\right)^{1/32}\right)
    \]
    points such that, after renumbering them as $x_1,\dots,x_{k''}$ and all lines accordingly, we have for every $i \in [k'']$, $\alpha \in \{1,2,3\}$,
     \[
     \ell_i^\alpha\cap \conv (\bigcup_{j \in [k'']\backslash\{i\}}\{x_j\})=\es.
     \]
\end{prop}

\begin{proof}[Proof of \cref{selectpt}]

    We will select $k''+2$ points, renumber them as $x_0,x_1,\dots,x_{k''+1}$ in the order obtained in the proof. Fix $i \in [k'']$ and $\alpha \in\{1,2,3\}$, and let $v_i^\alpha$ be a direction vector of $\ell_i^\alpha$. We claim that to ensure
    \[
    \ell_i^\alpha\cap \conv \left(\bigcup_{j \in [k'']\backslash\{i\}}\{x_j\}\right)=\es,
    \]
    it suffices to show that 
    \[
    \det(v_i^\alpha,x_h-x_i,x_j-x_i)
    \]
    has the same nonzero sign for all $0\leqs h<i<j\leqs k''+1$. Indeed, let $K=\conv\{x_h\mid h<i\}$ and $K'=\conv\{x_j\mid j>i\}$. By multilinearity of the determinant, for any $p \in K$ and $p' \in K'$, we have $\det(v_i^\alpha,p-x_i,p'-x_i)\neq 0$. Thus, $\ell_i^\alpha$ is disjoint from every segment between a point in $K$ and a point in $K'$, hence also from $\conv(K\cup K')$. Discarding $x_0$ and $x_{k''+1}$ yields the desired conclusion.
    
    \textbf{Step 1.} We select $m$ points $y_1,\dots,y_m$ from $\{x_1,\dots,x_{k'}\}$. If $y_i=x_j$, let $w_i^\alpha=v_j^\alpha$. We require that for every $h<i<j$ and
$\alpha\in\{1,2,3\}$,
    \[
    \sgn\det(w_i^\alpha,y_h-y_i,y_j-y_i)=\sgn\det(w_i^\alpha,y_h-y_i,y_m-y_i)\neq 0.
    \]
    We proceed as follows.

    Choose $y_1$ arbitrarily.

    Choose $y_2$ arbitrarily among the remaining points. Fix one of the three lines associated with $y_2$. This line and $y_1$ determine a plane. Keep the points in the open half-space containing the larger number of the remaining points, and repeat this procedure for the other two lines. Thus, we keep at least $(k'-2)/8$ points. Continue this procedure. 
    
    Choose $y_i$ arbitrarily among the remaining points. Fix one of the three lines associated with $y_i$. Together with the previously selected points $y_1,\dots,y_{i-1}$, this line determines at most $i-1$ planes. Since these planes share a common line, they divide the space into at most $2(i-1)$ regions. Keep the points in the open region containing the largest number of remaining points and repeat this procedure for the other two lines. Thus, if there are $r_{i-1}$ points before choosing $y_i$, we keep at least
        \[
        \frac{r_{i-1}-1}{(2(i-1))^3}
        \]
    points.

    We repeat this process until no points remain. By construction, the selected points satisfy the desired sign condition. Indeed, for any fixed $h<i$ and $\alpha$, all subsequent points $y_j$ lie in the same open half-space determined by the plane passing $y_h$ and $y_i$ and parallel to the directional vector $w_i^\alpha$.

    Since $r_1=k'-1$, $r_m=0$ and $r_{i-1}+1\leqs 8(i-1)^3(r_i+1)$ for every $2\leqs i\leqs m$, we obtain $k'\leqs 8^{m-1}((m-1)!)^3$. Hence
    \[
    m=\Omega\left(\frac{\log k'}{\log\log k'}\right).
    \]

    \textbf{Step 2.} We select $k''+2$ points from $\{y_1,\dots,y_{m}\}$ and renumber them as $x_0,\dots,x_{k''+1}$. Take a generic plane $H$ not containing $y_m$. By passing to a subsequence of at least $(m-1)/2$ points from $y_1,\dots,y_{m-1}$, we may assume that they all lie on the same side of the plane through $y_m$ parallel to $H$. Project these points and the three lines associated with each of them centrally from $y_m$ onto $H$. By abuse of notation, we still denote the projected points by $y_i$. Choose a coordinate system on $H$ such that all these points have distinct $x$-coordinates and none of the projected lines is vertical. By \cite{ES1}, we can find a subsequence of at least $((m-1)/2)^{1/2}=\Omega(m^{1/2})$ points whose $x$-coordinates are strictly increasing or strictly decreasing. By reversing the $x$-axis if necessary, we assume that they are strictly increasing. For each $i$, denote the three projected lines associated with $y_i$ by $\ell_i'^1,\ell_i'^2,\ell_i'^3$ in increasing order of slope. Again by \cite{ES1}, we can find a subsequence of at least $\Omega(m^{1/4})$ points such that the slopes of the lines $\ell_i'^2$ are strictly increasing or strictly decreasing. By reversing the $y$-axis and exchanging $\ell_i'^1$ and $\ell_i'^3$ if necessary, we assume that they are strictly increasing.

    First, we find a subsequence satisfying the desired sign condition for $\alpha=2$. Renumber the remaining points as $y_1,\dots ,y_{m'}$ and define a partial order $\prec$ on them by
    \[
    y_i \prec y_j \iff i<j \text{ and $y_i$ is above } \ell_j'^2.
    \]
    Indeed, if $y_i\prec y_j$ and $y_j\prec y_k$, then $\ell_j'^2$ lies above $\ell_k'^2$ on the left of $y_j$, since its slope is smaller. Thus, $y_i\prec y_k$. By Dilworth's theorem, there exists a chain or antichain of size at least $m'^{1/2}$. In any chain (respectively, an antichain), for any $h<i$, $y_h$ lies above (respectively, below) $\ell_i'^2$. Returning to the original points in $\R^3$, we see that for each fixed $i$, all points $y_h$ with $h<i$ lie on the same side of the plane spanned by $y_m$ and $\ell_i'^2$. Thus, the determinant
    \[
    \det(w_i^2,y_h-y_i,y_m-y_i)
    \]
    has the same nonzero sign for all $h<i$. Together with Step 1, this yields the desired sign condition for $\alpha=2$.
    
    If we obtain a chain of size at least $m'^{1/2}$, then since the slope of $\ell_i'^3$ is greater than that of $\ell_i'^2$, for any $h<i$, $y_h$ also lies above $\ell_i'^3$. Similarly, if we obtain an antichain of size at least $(m')^{1/2}$, then since the slope of $\ell_i'^1$ is smaller than that of $\ell_i'^2$, for any $h<i$, $y_h$ also lies below $\ell_i'^1$. Thus, in the former (respectively, latter) case, the desired sign condition also holds for $\alpha=3$ (respectively, $\alpha=1$). It remains to establish the sign condition for only one of the three lines. Repeating the same argument for this line starting from the selection of a monotone subsequence of slopes, we obtain a subsequence of
    \[
    \Omega(m^{1/32})=\Omega\left(\left(\frac{\log k'}{\log \log k'}\right)^{1/32}\right)
    \]
    points. Discarding the first and last points gives the desired result.
\end{proof}

We now proceed to the proof of our corollary, using \cref{selection2} to ``approximate'' the simplices by points.

\begin{proof}[Proof of \cref{coro_selection3}]
    Select $k''+2$ points from $x_1,\dots,x_{k'}$ as in the proof of \cref{selectpt}, and renumber them as $x_0,\dots,x_{k''+1}$. Fix $i\in[k'']$ and $\alpha\in\{1,2,3\}$. By our choice of the points and \cref{selection2}, the determinant
    \[
    \det(v_i^\alpha,p_h-x_i,p_j-x_i)
    \]
    has the same sign for all $h<i<j$ and all $p_h\in S_h$, $p_j\in S_j$. Let
    \[
    K=\conv\left(\bigcup_{h<i}S_h\right)\text{ and } K'=\conv\left(\bigcup_{j>i}S_j\right).
    \]
    By multilinearity of the determinant, for any $p\in K$ and $p'\in K'$, we have
    \[
    \det(v_i^\alpha,p-x_i,p'-x_i)\neq 0.
    \]
    Thus, by the exact same argument as in the proof of \cref{selectpt}, $\ell_i^\alpha$ is disjoint from $\conv(K\cup K')$. Discarding $S_0$ and $S_{k''+1}$ gives the desired result.
\end{proof}


\subsection{Proof of Auxiliary Results}

\begin{proof}[Proof of \cref{prop_glue}]
    Let $A$ be a $\cn_i'$-cap in $S_i$, and fix any $p \in  A$. It suffices to prove that $p$ is an extremal point of $\conv (A\cup \cn_i)$. Since $p$ is an extremal point of $\conv (A\cup \cn_i')$, there exists a supporting plane $T$ of $\conv(A\cup\cn_i')$ at $p$ such that 
    \[
    T\cap\conv (A\cup \cn_i')=\{p\}.
    \]
    Let $T^+$ denote the open half-space determined by $T$ containing all other points of $\conv(A\cup\cn_i')$. Fix any point $p' \in \cn_i \setminus \cn_i'$. Since each $S_j$ is convex, we can choose $x_j\in S_j$ for each $j\neq i$ such that $p'\in\conv\{x_j\mid j\neq i\}$. Take $x_i=p$ and $K=\conv\{x_1,\dots,x_t\}$. By our assumption and the remark above, all vertices of $K$ adjacent to $p$ lie in $T^+$. Since $K$ is contained in the cone generated by the edges incident to $p$, every point of $K$ other than $p$ lies in $T^+$, i.e.,
    \[
    K\setminus\{p\} \subseteq T^+,
    \]
    and in particular $p'\in T^+$. Hence, $\cn_i\subseteq T^+$, and thus
    \[
    T\cap\conv(A\cup\cn_i)=\{p\},
    \]
    as desired.
    
\end{proof}

\begin{proof}[Proof of \cref{lem_count}]
    Let $V, E,$ and $F$ be the number of vertices, edges and faces of $G$, respectively. By Euler's formula,
    \[
    F-E+V=2.
    \]
    Since each face contains at least $3$ edges and each edge belongs to exactly $2$ faces, we have
    \[
    3F\leqs 2E. 
    \]
    Hence, $E \leqs 3V-6$. Let $\bar{d}$ denote the average degree of $G$. Then
    \[
     \bar{d}=\frac{2E}{V}\leqs \frac{6V-12}{V}\leqs 6.
    \]
    Thus, by Markov's inequality, at least half of the vertices has degree at most $12$, as desired.
\end{proof}

\section{Acknowledgments}

I would like to thank Professor Marius Tiba for a lot of helpful discussions. I would also like to thank him for being very enthusiastic and encouraging.



\end{document}